\documentclass[9pt,reqno]{amsart}
\usepackage{graphicx}
\usepackage{verbatim}
\usepackage{textcomp}
\usepackage{amssymb}
\usepackage{cite}
\usepackage{amsmath}
\usepackage{latexsym}
\usepackage{amscd}
\usepackage{amsthm}
\usepackage{mathrsfs}
\usepackage{bm}
\usepackage{url}
\usepackage{hyperref}
\usepackage{bookmark}
\allowdisplaybreaks[3]
\newtheorem{thm}{Theorem}[section]

\newtheorem{lem}[thm]{Lemma}

\theoremstyle{definition}

\theoremstyle{remark}
\newtheorem{rem}{Remark}[section]
\numberwithin{equation}{section}
\begin{document}
\title[Gradient estimates for Leibenson's equation]
{Gradient estimates for Leibenson's equation on complete Riemannian manifolds }

\author{Mengzhen Cheng}
\author{Guangyue Huang}
\author{Bingqing Ma}
\address{School of Mathematics and Statistics, Henan Normal University, Xinxiang 453007, P.R.China  }

\email{mzcheng26@126.com(M. Cheng) }
\email{hgy@htu.edu.cn(G. Huang) }
\email{bqma@htu.edu.cn(B. Ma) }

\thanks{The research of the authors is supported by key projects of the Natural Science Foundation of Henan Province (No. 252300421303) and Key Research Project Plan for Higher Education Institutions of Henan Province (No.27B110003).}
\thanks{Corresponding author: bqma@htu.edu.cn(B. Ma)}

\begin{abstract}
We study global Li--Yau type gradient estimates for positive smooth solutions of Leibenson's equation
\[
u_t=\Delta_p(u^q),\qquad p>1,\quad q>0,
\]
on complete Riemannian manifolds with Ricci curvature bounded below.
When $p>2$, we prove that a uniform upper bound on the pressure coefficient suffices for the global slow diffusion estimate, answering S\"urig's question in this setting. We also obtain a corresponding estimate for fast diffusion.
When $1<p<2$, we derive a necessary condition on the growth exponent of the pressure coefficient and establish global gradient estimates for both slow and fast diffusion under suitable spatial growth and curvature conditions.
None of these estimates requires a uniform positive lower bound on the pressure coefficient. The proofs rely mainly on Caccioppoli-type inequalities and the volume comparison theorem.
\end{abstract}

\subjclass[2010]{35K55; 58J35.}

\keywords{Leibenson's equation; gradient estimates; doubly nonlinear equation}

\maketitle

\section{Introduction}
Let $(M, g)$ be an $n$-dimensional complete Riemannian manifold with the metric $g$.
The equation
\begin{equation}\label{PME}
u_t=\Delta(u^q)
\end{equation}
with $q>1$ is called the porous medium equation which can be seen as a nonlinear extension of the classical heat equation. The equation \eqref{PME} with $q\in (0,1)$ is called the fast diffusion equation which appears in plasma physics and in geometric flows, and it is remarkably different from the porous medium equation. For related research and some improvements of \eqref{PME}, see \cite{Aronson79,LNVV2009,HL2014,HHL2013,HS2025,HS2026} and the references therein.

In this paper, we consider the following generalized equation
\begin{equation}\label{eq:intro-leibenson}
 u_t=\Delta_p(u^q)
\end{equation}
which is called {\em Leibenson's equation} and is also known as a doubly nonlinear evolution equation, where $p>1$, $q>0$, and $\Delta_p$ denotes the $p$-Laplacian defined by $\Delta_p w={\rm div}(|\nabla w|^{p-2}\nabla w)$.
When $p=2$, equation \eqref{eq:intro-leibenson} reduces to \eqref{PME}.
In \cite{WC2014}, Wang and Chen obtained Li-Yau type gradient estimates for positive solutions
for a closed Riemannian manifold with nonnegative Ricci curvature. For Li-Xu type, Hamilton type and Davies type gradient estimates on such manifolds, see Chen and Xiong's study in \cite{CX2015} (for more study of \eqref{eq:intro-leibenson}, see \cite{YW2018,GS2024,GS2025,W2026,W2021}).

Recently, S\"urig \cite{Surig2025} studied gradient estimates for positive solutions to \eqref{eq:intro-leibenson} under the condition that the Ricci curvature is bounded from below and considered the slow diffusion case $q(p-1)>1$
and the fast diffusion case $q(p-1)<1$, respectively. For the slow diffusion case $q(p-1)>1$, we let
\begin{equation}\label{eq:intro-slow-pressure}
 \delta:=q(p-1)-1>0,\qquad
 v=\frac{q(p-1)}{\delta}u^{\frac{\delta}{p-1}},
\end{equation}
then \eqref{eq:intro-leibenson} becomes
\begin{equation}\label{eq:intro-slow-equation}
 v_t=\frac{\delta}{p-1}v\Delta_p v+|\nabla v|^p;
\end{equation}
For the fast diffusion case $q(p-1)<1$, we let
\begin{equation}\label{eq:intro-fast-pressure}
 D:=1-q(p-1)>0,\qquad
 v=\frac{q(p-1)}{D}u^{-\frac{D}{p-1}},
\end{equation}
then \eqref{eq:intro-leibenson} becomes
\begin{equation}\label{eq:intro-fast-equation}
 v_t=\frac{D}{p-1}v\Delta_p v-|\nabla v|^p.
\end{equation}

At points where $|\nabla v|>0$, we let
\begin{equation}\label{eq:intro-coefficient}
\Lambda:=\Lambda(v,\nabla v)=v|\nabla v|^{p-2}.
\end{equation}
At critical points of $v$, we set $\Lambda=0$ for $p>2$ and $\Lambda=+\infty$ for $1<p<2$.
In the latter case, a pointwise upper bound on $\Lambda$ that is finite throughout the domain implies that $|\nabla v|>0$ everywhere.

For the slow diffusion case (the corresponding fast diffusion estimate is given
in \cite[Corollary 1.4]{Surig2025}), on complete noncompact manifolds with ${\rm Ric}\geq-Kg$, S\"urig \cite[Corollary 1.2]{Surig2025} proved the following global estimates:
\begin{equation}\label{eq:intro-surig-estimate}
\sup_{M}\left(\frac{|\nabla v|^p}{v}
-\alpha\frac{v_t}{v}\right)\leq \frac{C}{t}+\frac{nK\alpha^2\delta^2\Lambda_{\max}}{(p-1)(\alpha-1)}
\end{equation}
provided that
$$0<\Lambda_{\min}\leq\Lambda \leq\Lambda_{\max},$$
where $\alpha>1$, $t>0$ and the constant $C$ depends only on $n,p,q,\alpha$. Although the right-hand side of
\eqref{eq:intro-surig-estimate} does not involve $\Lambda_{\min}$,
the proof depends on this positive lower bound of $\Lambda$. Therefore, S\"urig \cite{Surig2025} asked the following open question: whether the global slow diffusion estimate remains valid if only a uniform
upper bound on $\Lambda \leq\Lambda_{\max}$ is assumed, that is, the global slow diffusion estimate can be relaxed to the condition that only $0\leq\Lambda \leq\Lambda_{\max}$.

S\"urig's proof uses Caccioppoli-type inequalities and Moser iteration
to establish a local mean value estimate, from which the global
pointwise bound is obtained. For $p>2$, we give an affirmative answer to S\"urig's question by combining an integral estimate with volume comparison.

\begin{thm}\label{thm:intro-slow-pgt2}
Let $(M,g)$ be an $n$-dimensional complete Riemannian manifold with ${\rm Ric}\geq-Kg$, where $K\geq0$ is a constant. Suppose that $u$ is a positive smooth solution of \eqref{eq:intro-leibenson} with $v$ defined by
\eqref{eq:intro-slow-pressure}, where $p>2$, $q>0$ and $\delta>0$ on $M\times(0,\infty)$.
If $0\leq\Lambda\leq\Lambda_{\max}$, then for every $\alpha>1$ and $t>0$,
\begin{equation}\label{eq:intro-thm11}
 \sup_{M}\left(\frac{|\nabla v|^p}{v}
 -\alpha\frac{v_t}{v}\right)
 \leq\frac{C}{t}
   +\frac{n\alpha^2\delta^2}{(p-1)^2(\alpha-1)}K\Lambda_{\max},
\end{equation}
where
\begin{equation}\label{eq:intro-C0}
 C=\frac{[2(p-1)+\delta+16(p-1)^2\delta]n\alpha^2\delta}
 {(p-1)^2(p+\alpha n\delta)}.
\end{equation}
\end{thm}

Estimate \eqref{eq:intro-thm11} requires no uniform positive lower bound on $\Lambda$.
Since $p>2$, its curvature term is no larger than that in \eqref{eq:intro-surig-estimate}.

\begin{thm}\label{thm:intro-fast-pgt2}
Let $(M,g)$ be an $n$-dimensional complete Riemannian manifold with ${\rm Ric}\geq-Kg$, where $K\geq0$ is a constant. Suppose that $u$ is a positive smooth solution of \eqref{eq:intro-leibenson} with $v$ defined by
\eqref{eq:intro-fast-pressure}, where $p>2$, $q>0$ and $D>0$, $p-nD>0$ on $M\times(0,\infty)$.
If $0\leq\Lambda\leq\Lambda_{\max}$, then for every $0<\alpha<1$ and $t>0$,
\begin{equation}\label{eq:intro-thm12}
 \sup_{x\in M}\left(\frac{|\nabla v|^p}{v}
 +\alpha\frac{v_t}{v}\right)
 \leq\frac{C}{t}+CK\Lambda_{\max},
\end{equation}
where $C>0$ depends only on $n,p,q,\alpha$.
\end{thm}

For $p>2$, we obtain \eqref{eq:intro-thm12} without the uniform positive lower bound on $\Lambda$ assumed in \cite[Corollary 1.4]{Surig2025}.

Next, we consider the case of $1<p<2$, which is different from the case $p>2$. In this case, a finite uniform upper bound on $\Lambda$ is incompatible with a globally positive smooth pressure defined on a complete
manifold, see Lemma \ref{lem:singular-growth-necessity}.
We therefore replace the uniform upper bound by a spatial growth
condition. That is, fix $o\in M$ and write $r(x)=d_g(o,x)$, we assume
\begin{equation}\label{eq:intro-growth}
 0<\Lambda\leq A(1+r(x))^\gamma,
 \qquad 2-p<\gamma\leq1,
\end{equation}
where $A>0$, and assume
\begin{equation}\label{eq:intro-variable-curvature}
 {\rm Ric}\geq-k(x)g,\qquad 0\leq k(x)\leq K,
 \qquad k(x)\Lambda\leq L,
\end{equation}
for a nonnegative function $k$ and constants $K,L\geq0$. Then, under the above assumptions, we obtain the following slow and fast diffusion estimates with $1<p<2$:

\begin{thm}\label{thm:intro-slow-plt2}
Let $(M,g)$ be an $n$-dimensional complete Riemannian manifold with ${\rm Ric}\geq-k(x)g$, where $k(x)$ is a nonnegative function. Suppose that $u$ is a positive smooth solution of \eqref{eq:intro-leibenson} with $v$ defined by
\eqref{eq:intro-slow-pressure}, where $1<p<2$, $q>0$ and $\delta=q(p-1)-1>0$ on $M\times(0,\infty)$. If $\Lambda$ satisfies \eqref{eq:intro-growth} and \eqref{eq:intro-variable-curvature}, then for every $\alpha>1$ and $t>0$,

1) for $2-p<\gamma<1$, then
 \begin{equation}\label{eq:intro-thm13-sublinear}
  \sup_{M}\left(\frac{|\nabla v|^p}{v}
 -\alpha\frac{v_t}{v}\right)
  \leq\frac{n\alpha^2\delta}{(p-1)(p+\alpha n\delta)t}+CL;
 \end{equation}

2) for $\gamma=1$, then
 \begin{equation}\label{eq:intro-thm13-linear}
  \sup_{M}\left(\frac{|\nabla v|^p}{v}
 -\alpha\frac{v_t}{v}\right)
  \leq\frac{e n\alpha^2\delta}{(p-1)(p+\alpha n\delta)}
  \,\biggl(\frac{1}{t}
 +\frac{32\delta A\sqrt{(n-1)K}}{(p-1)^2}\biggr)+CL.
 \end{equation}
In particular, when $K=0$, the sharper estimate  \eqref{eq:intro-thm13-sublinear} remains valid,\newline
where $C=C(n,p,q,\alpha)>0$.
\end{thm}

\begin{thm}\label{thm:intro-fast-plt2}
Let $(M,g)$ be an $n$-dimensional complete Riemannian manifold with ${\rm Ric}\geq-k(x)g$, where $k(x)$ is a nonnegative function. Suppose that $u$ is a positive smooth solution of \eqref{eq:intro-leibenson} with $v$ defined by
\eqref{eq:intro-fast-pressure}, where $1<p<2$, $q>0$, $D=1-q(p-1)>0$ and $p-nD>0$ on $M\times(0,\infty)$. If $\Lambda$ satisfies \eqref{eq:intro-growth} and \eqref{eq:intro-variable-curvature}, then for every $0<\alpha<1$ and $t>0$,

1) for $2-p<\gamma<1$, then
 \begin{equation}\label{eq:intro-thm14-sublinear}
  \sup_{M}\left(\frac{|\nabla v|^p}{v}
 +\alpha\frac{v_t}{v}\right)
  \leq\frac{p(1-\alpha)+\alpha nD}{(p-1)(p-nD)t}+CL;
 \end{equation}
2) for $\gamma=1$, then
 \begin{equation}\label{eq:intro-thm14-linear}
  \sup_{M}\left(\frac{|\nabla v|^p}{v}
 +\alpha\frac{v_t}{v}\right)
  \leq\frac{e[p(1-\alpha)+\alpha nD]}{(p-1)(p-nD)}
 \,\biggl(\frac{1}{t}
 +\frac{32DA\sqrt{(n-1)K}}{(p-1)^2}\biggr)+CL.
 \end{equation}
In particular, when $K=0$, the sharper estimate \eqref{eq:intro-thm14-sublinear} remains valid,\newline
where $C=C(n,p,q,\alpha)>0$.
\end{thm}

The necessity of the condition $\gamma>2-p$ in the above theorems is proved in
Lemma \ref{lem:singular-growth-necessity}.
If ${\rm Ric}\geq0$, the estimates
\eqref{eq:intro-thm13-sublinear} and \eqref{eq:intro-thm14-sublinear}
hold throughout the range $2-p<\gamma\leq1$.

\begin{rem}\label{rem:intro-lower-bound}
Regarding the boundedness of the pressure coefficient in the above estimates,
we further remark that, for a globally defined positive smooth pressure $v$ on a complete
Riemannian manifold $M$ without boundary, the coefficient
$\Lambda=v|\nabla v|^{p-2}$ cannot have a uniform positive lower bound when $p>2$
or a finite uniform upper bound when $1<p<2$.
Indeed, suppose that $\Lambda\geq a>0$ when $p>2$, or that
$\Lambda\leq A<\infty$ when $1<p<2$. Setting
\begin{equation*}
 W=v^{\frac{p-1}{p-2}},
\end{equation*}
we obtain
\begin{equation*}
 |\nabla W|
 =\frac{p-1}{|p-2|}\Lambda^{\frac{1}{p-2}}\geq c>0.
\end{equation*}
By the completeness of $M$, the normalized negative gradient flow $x(s)$ of $W$
is defined for all $s\geq0$ and satisfies
\begin{equation*}
 W(x(s))\leq W(x(0))-cs,\qquad s\geq0,
\end{equation*}
For sufficiently large $s$, the right-hand side is negative, contradicting $W>0$.
\end{rem}

The rest of this paper is organized as follows.
In section 2, under a uniform upper bound on the pressure coefficient for the case $p>2$, we establish the corresponding
integral estimates and use the volume comparison theorem to prove Theorems \ref{thm:intro-slow-pgt2} and \ref{thm:intro-fast-pgt2}, respectively.
In section 3, we consider the case $1<p<2$ and show the necessity of the condition $\gamma>2-p$, and then prove Theorems \ref{thm:intro-slow-plt2} and \ref{thm:intro-fast-plt2} by treating the sublinear and linear growth cases separately under the growth condition \eqref{eq:intro-growth} and the curvature condition
\eqref{eq:intro-variable-curvature}.

\section{Global gradient estimates for \texorpdfstring{$p>2$}{p>2}}

Throughout this section, we assume that $p>2$ and $q>0$.
We write $B_{x_0,R}=B(x_0,R)$ for the geodesic ball of radius $R$
centered at $x_0$, and $d\mu$ for the Riemannian volume measure.

\subsection{Slow diffusion}
\label{subsec:degenerate-slow}
As before, we assume that $\delta=q(p-1)-1>0$
and use the pressure variable \eqref{eq:intro-slow-pressure}.
For a smooth function $\psi$, set
\begin{equation}\label{eq:degenerate-linearized-operator}
 \mathcal{L}\psi
 ={\rm div}\bigl(|\nabla v|^{p-2}\mathsf{A}(\nabla\psi)\bigr),
\end{equation}
where at points with $|\nabla v|>0$,
\begin{equation}\label{eq:degenerate-tensor}
 \mathsf{A}(\nabla\psi)=\nabla\psi+(p-2)|\nabla v|^{-2}
 \langle\nabla v,\nabla\psi\rangle\nabla v.
\end{equation}
We also define
\begin{equation}\label{eq:degenerate-slow-parabolic-operator}
 \mathcal{F}=\partial_t-\frac{\delta}{p-1}v\mathcal{L}.
\end{equation}
Let $\Omega\subset M$ be open and let $I\subseteq[0,\infty)$ be a time interval on which the solution is smooth.

\begin{lem}[{\cite{WC2014}, \cite[Lemma 2.1]{Surig2025}}]
\label{lem:degenerate-slow-differential}
Let $u$ be a positive smooth solution of \eqref{eq:intro-leibenson}
in $\Omega\times I$, and let $v$ be defined by \eqref{eq:intro-slow-pressure}.
Assume that ${\rm Ric}\geq-Kg$ on $\Omega$ for some $K\geq0$.
For $\alpha>1$, set
\begin{equation*}
 y=\frac{|\nabla v|^p}{v},\qquad
 z=\frac{v_t}{v},\qquad F_\alpha=y-\alpha z.
\end{equation*}
Then, at points where $|\nabla v|>0$,
\begin{equation}\label{eq:degenerate-slow-differential}
 \mathcal{F}(F_\alpha)
 \leq\beta|\nabla v|^{p-2}\langle\nabla v,\nabla F_\alpha\rangle
 -c_n(y-z)^2-(p-1)(\alpha-1)z^2
 +c_\delta K|\nabla v|^{2(p-1)},
\end{equation}
where $\beta=2\delta+p$,
$c_n=\frac{(p-1)(n\delta+p)}{n\delta}$ and $c_\delta=\frac{p\delta}{p-1}$.
\end{lem}

To handle the curvature term in \eqref{eq:degenerate-slow-differential}, we use the auxiliary function
from \cite[Lemma 4.1]{Surig2025}.
Specifically, for constants $A,a,b>0$, set $t_* = \frac{a(1-\varepsilon)}{2Ab}$ and define $\varphi$:
\begin{equation}\label{eq:slow-auxiliary-function}
 \varphi(t)=
 \begin{cases}
  \displaystyle\frac{1}{At+\frac{a}{2b}}, & 0\leq t<t_*,\\[6pt]
  \displaystyle\frac{b}{a+\sqrt{A}\tanh\!\left(\sqrt{A}\,bt+\sqrt{A}\,\xi\right)},
  & t\geq t_*,
 \end{cases}
\end{equation}
where $0<\varepsilon<1$ and $\xi\in\mathbb{R}$ are chosen so that
$\varphi$ is continuous at $t_*$.

Using this auxiliary function, we obtain the following differential inequality.

\begin{lem}[{\cite[Lemma 2.2]{Surig2025}}]
\label{lem:degenerate-slow-shift}
Let $c_0=\frac{(p-1)(\alpha-1)[p(\alpha-1)+\alpha n\delta]}{n\delta\alpha^2}$,
$c_1=\frac{(p-1)(p+\alpha n\delta)}{n\delta\alpha^2}$, and
$c_2=\frac{2(p-1)p(\alpha-1)}{n\delta\alpha^2}$.
Under the assumptions of Lemma \ref{lem:degenerate-slow-differential},
suppose that $\Lambda\leq\Lambda_{\max}$
in $\Omega\times I$ for some $\Lambda_{\max}>0$.
For $K>0$, let $\varphi$ be defined by
\eqref{eq:slow-auxiliary-function}, with
$A=c_1$, $a=\frac{c_2}{2\sqrt{c_0}}$, and
$b=\frac{c_\delta K\Lambda_{\max}}{2\sqrt{c_0}}$.
For $K=0$, take $\varphi\equiv0$.
Set
\begin{equation}\label{eq:degenerate-slow-shift}
 f(x,t)=F_\alpha(x,t)-\varphi(t).
\end{equation}
Then, almost everywhere on $\{f>0\}$,
\begin{equation}\label{eq:degenerate-slow-shift-inequality}
 \mathcal{F}(f)
 \leq\beta|\nabla v|^{p-2}\langle\nabla v,\nabla f\rangle
 -c_1f^2-c_2yf.
\end{equation}
Moreover, by \eqref{eq:slow-auxiliary-function},
$0\leq\varphi(t)\leq 2b/a=
\frac{n\alpha^2\delta^2}{(p-1)^2(\alpha-1)}K\Lambda_{\max}$ for $K>0$,
and the same bound holds for $K=0$.
\end{lem}

In view of $F_\alpha=f+\varphi$ and the above bound on $\varphi$,
it suffices to estimate the positive part of $f$ to obtain the desired gradient estimate:
\begin{equation*}
 f_+=\max\{f,0\}.
\end{equation*}
The integral estimates in this section are obtained by positive-part truncation.
The constants and the required lower bound on $\lambda$ are independent of any
positive lower bound on $\Lambda$.
On $\{f>0\}$, we have $|\nabla v|>0$.
Using \eqref{eq:degenerate-slow-shift-inequality}, we obtain the following
Caccioppoli-type inequality for $f_+$.

\begin{lem}[{cf. \cite[Lemma 2.4]{Surig2025}}]
\label{lem:degenerate-slow-caccioppoli}
Under the assumptions of Lemma \ref{lem:degenerate-slow-shift},
let $\eta\geq0$ be bounded and Lipschitz in $\Omega\times I$,
with $\partial_t\eta\geq0$ and spatial support contained in a fixed
compact subset of $\Omega$.
Choose $t_1<t_2$ in $I$ and set $Q=\Omega\times[t_1,t_2]$.
Then, for all sufficiently large $\lambda>1$, depending only on
$n,p,q,\alpha$,
\begin{equation}\label{eq:degenerate-slow-caccioppoli}
 \left[\int_\Omega f_+^\lambda\eta^2\right]_{t_1}^{t_2}
 +c_3\int_Q\bigl|\nabla(f_+^{\frac{\lambda}{2}}\eta)\bigr|^2\Lambda
 +\lambda c_1\int_Q f_+^{\lambda+1}\eta^2
 \leq C_1\int_Q
 \bigl(\eta\partial_t\eta+|\nabla\eta|^2\Lambda\bigr)f_+^\lambda,
\end{equation}
where $c_3=\frac{a_p\delta}{p-1}$ and
$C_1=\frac{2(p-1)a_p+a_p^2\delta+16(p-1)^2\delta}{(p-1)a_p}$.
Here $a_p=\min\{p-1,1\}=1$.
\end{lem}

\begin{lem}
\label{lem:degenerate-slow-integral}
Let $(M^n,g)$ be complete with ${\rm Ric}\geq-Kg$, where $K\geq0$.
Let $T>0$ and let $u$ be a positive smooth solution
of \eqref{eq:intro-leibenson} on $M\times[0,T]$.
Let $v$ and $f$ be defined by \eqref{eq:intro-slow-pressure}
and \eqref{eq:degenerate-slow-shift}, respectively, and assume that
$\Lambda\leq\Lambda_{\max}$ on $M\times[0,T]$.
For $x_0\in M$ and $R>0$, write
\begin{equation}\label{eq:degenerate-ball-notation}
 B_{x_0,R}=B(x_0,R),\qquad
 B_{x_0,\frac{R}{2}}=B\left(x_0,\frac{R}{2}\right),
\end{equation}
and set
\begin{equation}\label{eq:degenerate-cylinders}
 Q_R=B_{x_0,R}\times[0,T],\qquad
 Q_{\frac{R}{2}}=B_{x_0,\frac{R}{2}}\times\left[\frac{T}{2},T\right].
\end{equation}
Then, for all sufficiently large $\lambda>1$,
\begin{equation}\label{eq:degenerate-slow-integral-bound}
 \|f_+\|_{L^{\lambda+1}(Q_{\frac{R}{2}})}
 \leq\frac{C_1}{c_1}
 \left(\frac{\lambda+1}{\lambda T}
 +\frac{4\Lambda_{\max}(\lambda+1)^2}{\lambda R^2}\right)
 \bigl(T\operatorname{vol}(B_{x_0,R})\bigr)^{\frac{1}{\lambda+1}},
\end{equation}
where $c_1$ and $C_1$ are the constants in
Lemma \ref{lem:degenerate-slow-caccioppoli}.
\end{lem}

\begin{proof}
We first choose the following spatial Lipschitz cutoff function:
\begin{equation}\label{eq:degenerate-spatial-cutoff}
 \eta_1(x)=
 \begin{cases}
 1, & d_g(x_0,x)\leq \frac{R}{2},\\[2pt]
 \dfrac{2(R-d_g(x_0,x))}{R},
 & \frac{R}{2}<d_g(x_0,x)<R,\\[6pt]
 0, & d_g(x_0,x)\geq R.
 \end{cases}
\end{equation}
Then $0\leq\eta_1\leq1$,
$\eta_1=1$ on $B_{x_0,\frac{R}{2}}$,
and $|\nabla\eta_1|\leq\frac{2}{R}$ almost everywhere.
By completeness, $\overline{B_{x_0,R}}$ is compact,
so $\eta_1$ has compact support in $M$.
Also choose
\begin{equation}\label{eq:degenerate-time-cutoff}
 \eta_2(t)=
 \begin{cases}
 \dfrac{2t}{T}, & 0\leq t<\frac{T}{2},\\[5pt]
 1, & \frac{T}{2}\leq t\leq T.
 \end{cases}
\end{equation}
Thus $\eta_2(0)=0$, $0\leq\eta_2\leq1$, and
$0\leq\eta_2'\leq\frac{2}{T}$ almost everywhere.
For a sufficiently large $\lambda>1$, set
\begin{equation}\label{eq:degenerate-combined-cutoff}
 \eta(x,t)
 =\eta_1(x)^{\lambda+1}
 \eta_2(t)^{\frac{\lambda+1}{2}}.
\end{equation}
Then $\eta=1$ on $Q_{\frac{R}{2}}$, $\eta(\cdot,0)=0$, and
\begin{equation}\label{eq:degenerate-cutoff-derivative-bounds}
\begin{aligned}
 \eta\partial_t\eta
 &=\frac{\lambda+1}{2}\eta_1^{2\lambda+2}\eta_2^\lambda\eta_2'
 \leq\frac{\lambda+1}{T}\eta^{\frac{2\lambda}{\lambda+1}},\\[3pt]
 |\nabla\eta|^2
 &=(\lambda+1)^2\eta_1^{2\lambda}\eta_2^{\lambda+1}|\nabla\eta_1|^2
 \leq\frac{4(\lambda+1)^2}{R^2}\eta^{\frac{2\lambda}{\lambda+1}}.
\end{aligned}
\end{equation}
In \eqref{eq:degenerate-slow-caccioppoli}, take $\Omega=M$,
$t_1=0$, and $t_2=T$, and use the cutoff $\eta$ above.
Since $\eta(\cdot,0)=0$, the initial term vanishes.
Discarding the nonnegative terminal and gradient terms
and using that $\eta$ vanishes outside $B_{x_0,R}$, we obtain
\begin{equation}\label{eq:degenerate-cutoff-energy}
 \lambda c_1\int_{Q_R} f_+^{\lambda+1}\eta^2
 \leq C_1\int_{Q_R} f_+^\lambda
 \bigl(\eta\partial_t\eta+\Lambda|\nabla\eta|^2\bigr).
\end{equation}
Using $\Lambda\leq\Lambda_{\max}$ and
\eqref{eq:degenerate-cutoff-derivative-bounds}, we deduce
\begin{equation}\label{eq:degenerate-before-holder}
 \lambda c_1\int_{Q_R} f_+^{\lambda+1}\eta^2
 \leq C_1
 \left(
 \frac{\lambda+1}{T}
 +\frac{4\Lambda_{\max}(\lambda+1)^2}{R^2}
 \right)
 \int_{Q_R} f_+^\lambda\eta^{\frac{2\lambda}{\lambda+1}}.
\end{equation}
H\"older's inequality gives
\begin{equation}\label{eq:degenerate-holder-bound}
 \int_{Q_R} f_+^\lambda\eta^{\frac{2\lambda}{\lambda+1}}
 \leq\left(\int_{Q_R} f_+^{\lambda+1}\eta^2\right)^{\frac{\lambda}{\lambda+1}}
 \bigl(T\operatorname{vol}(B_{x_0,R})\bigr)^{\frac{1}{\lambda+1}}.
\end{equation}
If $\int_{Q_R} f_+^{\lambda+1}\eta^2=0$, the conclusion is immediate.
Otherwise, substitute \eqref{eq:degenerate-holder-bound}
into \eqref{eq:degenerate-before-holder} and divide by
$\lambda c_1\bigl(\int_{Q_R} f_+^{\lambda+1}\eta^2\bigr)^{\frac{\lambda}{\lambda+1}}$.
Since $\eta=1$ on $Q_{\frac{R}{2}}$, this yields \eqref{eq:degenerate-slow-integral-bound}.
\end{proof}

\begin{lem}[Volume comparison {\cite[Section 7.1]{Petersen2016}}]
\label{lem:volume-growth}
Let $(M^n,g)$ be a complete Riemannian manifold
without boundary satisfying ${\rm Ric}\geq-Kg$
for some constant $K\geq0$.
Then, for every $x_0\in M$ and $R>0$,
\begin{equation}\label{eq:volume-growth}
 \operatorname{vol}(B_{x_0,R})
 \leq
 \omega_n R^n
 \exp\bigl(\sqrt{(n-1)K}\,R\bigr),
\end{equation}
where $\omega_n$ denotes the volume of the unit ball
in $\mathbb{R}^n$.
\end{lem}

In the proofs of the four theorems, we apply the integral estimates to
$u_\sigma(x,t)=u(x,t+\sigma)$, where $\sigma>0$. This solution is smooth
on $M\times[0,T]$ and satisfies the same assumptions. For simplicity,
we write $u$ for $u_\sigma$ until we let $\sigma\rightarrow0^+$.

\begin{proof}[\textbf{Proof of Theorem \ref{thm:intro-slow-pgt2}}]
Fix $\alpha>1$, $x_0\in M$, and $T>0$, and let $f$ be defined
by \eqref{eq:degenerate-slow-shift}.
For $R>0$, set
\begin{equation*}
 B_{x_0,R}=B(x_0,R),
 \qquad
 B_{x_0,\frac{R}{2}}=B\left(x_0,\frac{R}{2}\right).
\end{equation*}
\begin{equation}\label{eq:degenerate-global-cylinders}
 Q_R=B_{x_0,R}\times[0,T],
 \qquad
 Q_{\frac{R}{2}}=B_{x_0,\frac{R}{2}}
 \times\left[\frac{T}{2},T\right].
\end{equation}
By Lemma \ref{lem:degenerate-slow-integral},
for all sufficiently large $\lambda$,
\begin{equation}\label{eq:degenerate-global-integral-bound}
 \|f_+\|_{L^{\lambda+1}(Q_{\frac{R}{2}})}
 \leq\frac{C_1}{c_1}
 \left(
 \frac{\lambda+1}{\lambda T}
 +\frac{4\Lambda_{\max}(\lambda+1)^2}{\lambda R^2}
 \right)
 \bigl(T\operatorname{vol}(B_{x_0,R})\bigr)^{\frac{1}{\lambda+1}}.
\end{equation}
By Lemma \ref{lem:volume-growth}, we have
\begin{equation*}
 \operatorname{vol}(B_{x_0,R})
 \leq\omega_n R^n
 \exp\bigl(\sqrt{(n-1)K}\,R\bigr).
\end{equation*}
Take
\begin{equation}\label{eq:degenerate-global-exponent}
 \lambda=\lambda(R)=R^{\frac{3}{2}}.
\end{equation}
For sufficiently large $R$, \eqref{eq:degenerate-global-integral-bound}
holds with $\lambda=\lambda(R)$. The volume bound above gives
\begin{equation}\label{eq:degenerate-global-volume-upper}
\begin{aligned}
 \bigl(T\operatorname{vol}(B_{x_0,R})\bigr)^{\frac{1}{\lambda(R)+1}}
 &\leq
 \left(
 \omega_n T R^n
 \exp\bigl(\sqrt{(n-1)K}\,R\bigr)
 \right)^{\frac{1}{R^{\frac{3}{2}}+1}}\\
 &=
 \exp\left(
 \frac{\log(\omega_n T)+n\log R
 +\sqrt{(n-1)K}\,R}{R^{\frac{3}{2}}+1}
 \right).
\end{aligned}
\end{equation}
Letting $R\rightarrow\infty$ in \eqref{eq:degenerate-global-volume-upper}, we obtain
\begin{equation}\label{eq:degenerate-global-volume-limit}
 \limsup_{R\rightarrow\infty}
 \bigl(T\operatorname{vol}(B_{x_0,R})\bigr)^{\frac{1}{\lambda(R)+1}}
 \leq1.
\end{equation}
Moreover, as $R\rightarrow\infty$,
\begin{equation}\label{eq:degenerate-global-cutoff-limits}
 \frac{\lambda(R)+1}{\lambda(R)T}
 \longrightarrow\frac{1}{T},
 \qquad
 \frac{(\lambda(R)+1)^2}{\lambda(R)R^2}
 \longrightarrow0.
\end{equation}
Set $H=f_+(x_0,T)$.
If $H=0$, the desired bound is immediate.
Otherwise, fix $0<\xi<H$.
By continuity, there exist $r_\xi>0$ and
$0<t_\xi<\frac{T}{2}$ such that the fixed neighborhood
\begin{equation}\label{eq:degenerate-fixed-neighborhood}
 E_\xi=B_{x_0,r_\xi}\times[T-t_\xi,T]
\end{equation}
satisfies $f_+\geq H-\xi$ on $E_\xi$.
Its space-time measure satisfies
$0<|E_\xi|=t_\xi\operatorname{vol}(B_{x_0,r_\xi})<\infty$.
For sufficiently large $R$, we have $E_\xi\subset Q_{\frac{R}{2}}$, and hence
\begin{equation}\label{eq:degenerate-pointwise-comparison}
 (H-\xi)|E_\xi|^{\frac{1}{\lambda(R)+1}}
 \leq\|f_+\|_{L^{\lambda(R)+1}(Q_{\frac{R}{2}})}.
\end{equation}
Since $E_\xi$ is fixed and $0<|E_\xi|<\infty$,
we have $|E_\xi|^{\frac{1}{\lambda(R)+1}}\rightarrow1$.
Letting $R\rightarrow\infty$ in \eqref{eq:degenerate-pointwise-comparison}
and using \eqref{eq:degenerate-global-integral-bound}
together with the preceding limits, we obtain
\begin{equation*}
 H-\xi\leq\frac{C_1}{c_1T}.
\end{equation*}
Letting $\xi\rightarrow0^+$ gives
\begin{equation}\label{eq:degenerate-global-positive-part}
 f_+(x_0,T)\leq\frac{C_1}{c_1T}.
\end{equation}
Finally, Lemma \ref{lem:degenerate-slow-shift} gives
\begin{equation}\label{eq:degenerate-global-slow-conclusion}
 F_\alpha(x_0,T)
 \leq f_+(x_0,T)+\varphi(T)
 \leq\frac{C_1}{c_1T}
 +\frac{n\alpha^2\delta^2}{(p-1)^2(\alpha-1)}
 K\Lambda_{\max}.
\end{equation}

For any original time $t>0$, take $T=t-\sigma$ with $0<\sigma<t$ and let
$\sigma\rightarrow0^+$. Since $C_1/c_1=C$, with $C$ given by
\eqref{eq:intro-C0}, taking the supremum over $x_0\in M$ gives
\eqref{eq:intro-thm11}.
\end{proof}

\subsection{Fast diffusion}
\label{subsec:degenerate-fast}

As before, we assume that $D=1-q(p-1)>0$ and $p-nD>0$
and use the pressure variable \eqref{eq:intro-fast-pressure}.
Using this pressure, define $\mathsf{A}$, $\mathcal{L}$, and $\Lambda$
as in the preceding subsection. We also define
\begin{equation}\label{eq:degenerate-fast-parabolic-operator}
 \mathcal{F}=\partial_t-\frac{D}{p-1}v\mathcal{L}.
\end{equation}
\begin{lem}[{\cite{WC2014}; \cite[Lemma 3.1]{Surig2025}}]
\label{lem:degenerate-fast-differential}
Let $u$ be a positive smooth solution of \eqref{eq:intro-leibenson}
in $\Omega\times I$, and let $v$ be defined by \eqref{eq:intro-fast-pressure}.
Assume that ${\rm Ric}\geq-Kg$ on $\Omega$ for some $K\geq0$.
For $0<\alpha<1$, set
\begin{equation}\label{eq:degenerate-fast-quantities}
 y=\frac{|\nabla v|^p}{v},\qquad
 z=\frac{v_t}{v},\qquad F_\alpha=y+\alpha z.
\end{equation}
Then, at points where $|\nabla v|>0$, we have
\begin{equation}\label{eq:degenerate-fast-differential}
\begin{aligned}
 \mathcal{F} (F_\alpha)
 &\leq-\beta|\nabla v|^{p-2}
 \langle\nabla v,\nabla F_\alpha\rangle
 -c_n(y+z)^2-(p-1)(1-\alpha)z^2
 +c_D K|\nabla v|^{2(p-1)},
\end{aligned}
\end{equation}
where $\beta=p-2D$,
$c_n=\frac{(p-1)(p-nD)}{nD}$, and
$c_D=\frac{pD}{p-1}$.
\end{lem}

Subtracting a function of time from $F_\alpha$ in
\eqref{eq:degenerate-fast-differential}, we obtain the following inequality.

\begin{lem}[{\cite[Lemma 3.2]{Surig2025}}]
\label{lem:degenerate-fast-shift}
Let $c_0=\frac{(p-1)(1-\alpha)[p(1-\alpha)+\alpha nD]}{nD\alpha^2}$,
$c_1=\frac{(p-1)(p-\alpha nD)}{nD\alpha^2}$, and
$c_2=\frac{2(p-1)p(1-\alpha)}{nD\alpha^2}$.
Under the assumptions of Lemma \ref{lem:degenerate-fast-differential},
suppose that $\Lambda\leq\Lambda_{\max}$
in $\Omega\times I$ for some $\Lambda_{\max}>0$.
Let $\varphi$ be a nonnegative locally Lipschitz
function on $I$, and set
\begin{equation}\label{eq:degenerate-fast-shift}
 f(x,t)=F_\alpha(x,t)-\varphi(t).
\end{equation}
Then, almost everywhere on $\{|\nabla v|>0\}$,
\begin{equation}\label{eq:degenerate-fast-shift-inequality}
\begin{aligned}
 \mathcal{F} (f)
 &\leq-\beta|\nabla v|^{p-2}
 \langle\nabla v,\nabla f\rangle
 -c_0y^2+c_2yf+c_2y\varphi\\
 &\qquad-c_1f^2-2c_1f\varphi-c_1\varphi^2
 +c_DK\Lambda_{\max}y-\varphi',
\end{aligned}
\end{equation}
\end{lem}

Since $4c_0c_1-c_2^2>0$, take $\tau>0$, fix $\varepsilon_2=\frac{1}{2}\left(c_0-\frac{c_2^2}{4c_1}\right)$, and set
\begin{equation*}
 a=c_1-\frac{c_2^2}{4(c_0-\varepsilon_2)},\qquad
 b=\frac{(c_DK\Lambda_{\max})^2}{\varepsilon_2}.
\end{equation*}
For $K>0$, choose the auxiliary function from \cite[Lemma 4.3]{Surig2025}:
\begin{equation}\label{eq:fast-auxiliary-function}
 \varphi(t)=\sqrt{\frac{b}{a}}\tanh\!\left(\sqrt{ab}\,(t+\tau)\right).
\end{equation}
For $K=0$, take $\varphi\equiv0$.

With this choice of $\varphi$, we obtain the following Caccioppoli-type inequality.

\begin{lem}[{cf. \cite[Lemma 3.3]{Surig2025}}]
\label{lem:degenerate-fast-caccioppoli}
Under the assumptions of Lemma \ref{lem:degenerate-fast-shift},
let $\varphi$ be chosen as above.
Then $\varphi$ is nonnegative and locally Lipschitz on $I$,
and there exist constants $\varepsilon_3,C>0$,
depending only on $n,p,q,\alpha$, such that
\begin{equation}\label{eq:degenerate-fast-auxiliary}
 0\leq\varphi(t)\leq CK\Lambda_{\max}.
\end{equation}
Let $f$ be defined by \eqref{eq:degenerate-fast-shift},
and let $\eta\geq0$ be bounded and Lipschitz in $\Omega\times I$,
with $\partial_t\eta\geq0$ and spatial support contained
in a fixed compact subset of $\Omega$.
Choose $t_1<t_2$ in $I$ and set $Q=\Omega\times[t_1,t_2]$.
Then, for all sufficiently large $\lambda>1$,
depending only on $n,p,q,\alpha$,
\begin{equation}\label{eq:degenerate-fast-caccioppoli}
 \left[\int_\Omega f_+^\lambda\eta^2\right]_{t_1}^{t_2}
 +c_3\int_Q\Lambda
 \bigl|\nabla(f_+^{\frac{\lambda}{2}}\eta)\bigr|^2
 +\lambda\varepsilon_3\int_Q f_+^{\lambda+1}\eta^2
 \leq C_1\int_Q f_+^\lambda
 \bigl(\eta\partial_t\eta+\Lambda|\nabla\eta|^2\bigr),
\end{equation}
where $c_3=\frac{a_pD}{p-1}$ and
$C_1=\frac{2a_p(p-1)+a_p^2D+32D(p-1)^2}{a_p(p-1)}$.
Here $a_p=\min\{p-1,1\}=1$.
\end{lem}

\begin{proof}[\textbf{Proof of Theorem \ref{thm:intro-fast-pgt2}}]
Fix $0<\alpha<1$, $x_0\in M$, and $T>0$.
Choose $\varphi$ as in Lemma \ref{lem:degenerate-fast-caccioppoli}
and define $f$ by \eqref{eq:degenerate-fast-shift}.
For $R>0$, set
\begin{equation}\label{eq:degenerate-fast-cylinders}
 Q_R=B_{x_0,R}\times[0,T],
 \qquad
 Q_{\frac{R}{2}}=B_{x_0,\frac{R}{2}}
 \times\left[\frac{T}{2},T\right].
\end{equation}
Applying Lemma \ref{lem:degenerate-fast-caccioppoli} on $M\times[0,T]$
with the cutoff \eqref{eq:degenerate-combined-cutoff}, and using
\eqref{eq:degenerate-cutoff-derivative-bounds} and H\"older's inequality,
we obtain, for all sufficiently large $\lambda$,
\begin{equation}\label{eq:degenerate-fast-integral-bound}
 \|f_+\|_{L^{\lambda+1}(Q_{\frac{R}{2}})}
 \leq\frac{C_1}{\varepsilon_3}
 \left(
 \frac{\lambda+1}{\lambda T}
 +\frac{4\Lambda_{\max}(\lambda+1)^2}{\lambda R^2}
 \right)
 \bigl(T\operatorname{vol}(B_{x_0,R})\bigr)^{\frac{1}{\lambda+1}}.
\end{equation}
Take $\lambda(R)=R^{\frac{3}{2}}$.
Letting $R\rightarrow\infty$ in \eqref{eq:degenerate-fast-integral-bound},
and using \eqref{eq:degenerate-global-volume-limit} and
\eqref{eq:degenerate-global-cutoff-limits} together with the same pointwise
comparison as in the proof of Theorem \ref{thm:intro-slow-pgt2}, we obtain
\begin{equation}\label{eq:degenerate-fast-positive-part}
 f_+(x_0,T)\leq\frac{C_1}{\varepsilon_3T}.
\end{equation}

Finally, using $F_\alpha=f+\varphi$ and \eqref{eq:degenerate-fast-auxiliary},
we obtain
\begin{equation}\label{eq:degenerate-fast-conclusion}
 F_\alpha(x_0,T)
 \leq f_+(x_0,T)+\varphi(T)
 \leq\frac{C_1}{\varepsilon_3T}
 +CK\Lambda_{\max}.
\end{equation}
For any original time $t>0$, take $T=t-\sigma$ with $0<\sigma<t$ and let $\sigma\rightarrow0^+$.
Taking the supremum over $x_0\in M$ and
enlarging $C$ to satisfy $C\geq C_1/\varepsilon_3$ gives \eqref{eq:intro-thm12}.
\end{proof}

\section{Global gradient estimates for \texorpdfstring{$1<p<2$}{1<p<2}}

Throughout this section, we assume that $1<p<2$ and $q>0$.

\begin{lem}
\label{lem:singular-growth-necessity}
Let $v>0$ be a smooth function on a complete,
connected Riemannian manifold $(M^n,g)$ without boundary.
Suppose that, for some $A>0$ and $\gamma\in\mathbb{R}$,
\begin{equation}\label{eq:singular-growth-general}
 v|\nabla v|^{p-2}
 \leq A(1+r(x))^\gamma
 \qquad\text{on }M,
\end{equation}
where $r(x)=d_g(o,x)$ for a fixed point $o\in M$.
Then $\gamma>2-p$.
In particular, $v|\nabla v|^{p-2}$ cannot have
a finite uniform upper bound on $M$.
\end{lem}

\begin{proof}
Suppose, to the contrary, that $\gamma\leq2-p$.
If $\gamma<0$, \eqref{eq:singular-growth-general} also holds with $\gamma=0$.
We may therefore assume that $0\leq\gamma\leq2-p$.
Since the right-hand side of \eqref{eq:singular-growth-general} is finite
and $v>0$, we have $|\nabla v|>0$. Set
\begin{equation}\label{eq:singular-growth-transform}
 w=v^{-\frac{p-1}{2-p}}>0.
\end{equation}
A direct calculation gives
\begin{equation}\label{eq:singular-growth-gradient-bound}
\begin{aligned}
 |\nabla w|
 &=\frac{p-1}{2-p}
 v^{-\frac{1}{2-p}}|\nabla v|
 =\frac{p-1}{2-p}\Lambda^{-\frac{1}{2-p}}\\
 &\geq
 \frac{p-1}{2-p}
 A^{-\frac{1}{2-p}}
 (1+r)^{-\frac{\gamma}{2-p}}.
\end{aligned}
\end{equation}

Let $\sigma$ be an integral curve of the smooth unit
vector field $-\frac{\nabla w}{|\nabla w|}$.
Since $M$ is complete and this vector field has unit length,
$\sigma$ is defined on $[0,\infty)$. Along $\sigma$, we have
\begin{equation}\label{eq:singular-growth-flow}
 \frac{d}{d\ell}w(\sigma(\ell))
 =-|\nabla w|(\sigma(\ell)),
 \qquad
 r(\sigma(\ell))\leq r(\sigma(0))+\ell.
\end{equation}
For every $S>0$, integration along $\sigma$ gives
\begin{equation}\label{eq:singular-growth-contradiction}
 w(\sigma(0))-w(\sigma(S))
 \geq
 \frac{p-1}{2-p}A^{-\frac{1}{2-p}}
 \int_0^S
 \bigl(1+r(\sigma(0))+\ell\bigr)^{-\frac{\gamma}{2-p}}
 \,d\ell.
\end{equation}
Since $\gamma/(2-p)\leq1$, the right-hand side diverges as $S\rightarrow\infty$,
whereas the left-hand side is bounded above by $w(\sigma(0))$.
This contradiction proves $\gamma>2-p$.
In particular, a finite uniform upper bound, corresponding to $\gamma=0$, is impossible.
\end{proof}

Let $v$ denote the positive pressure defined by \eqref{eq:intro-slow-pressure}
in the slow diffusion case and by \eqref{eq:intro-fast-pressure} in the fast diffusion case.

\subsection{Slow diffusion}
\label{subsec:singular-slow}

We assume that $\delta=q(p-1)-1>0$. Let $(M^n,g)$ be a complete,
connected Riemannian manifold without boundary.
Assume that
\begin{equation}\label{eq:singular-curvature-assumptions}
 {\rm Ric}\geq-k(x)g,\qquad
 0\leq k(x)\leq K,\qquad
 k(x)\Lambda(v,\nabla v)\leq L,
\end{equation}
and
\begin{equation}\label{eq:singular-coefficient-assumptions}
 0<\Lambda(v,\nabla v)
 =v|\nabla v|^{p-2}
 \leq A(1+r(x))^\gamma,
 \qquad 2-p<\gamma\leq1,
\end{equation}
where $K,L\geq0$, $A>0$, and
$r(x)=d_g(o,x)$ for a fixed point $o\in M$.
We use the notation of Subsection \ref{subsec:degenerate-slow}. In particular,
\begin{equation}\label{eq:singular-slow-operators}
 \mathcal{L}\psi
 ={\rm div}
 \bigl(|\nabla v|^{p-2}\mathsf{A}(\nabla\psi)\bigr),
 \qquad
 \mathcal{F}
 =\partial_t-\frac{\delta}{p-1}v\mathcal{L}.
\end{equation}
\begin{proof}[\textbf{Proof of Theorem \ref{thm:intro-slow-plt2}}]
Fix $\alpha>1$, $x_0\in M$, and $T>0$.
Since $k(x)\Lambda\leq L$, the curvature term satisfies
\begin{equation}\label{eq:singular-slow-curvature-term}
 c_\delta k(x)|\nabla v|^{2(p-1)}
 =c_\delta k(x)\Lambda y
 \leq c_\delta Ly.
\end{equation}
Using this bound in the pointwise calculation in \cite{WC2014}
(see also \cite[Lemma 2.1]{Surig2025}), we obtain
\begin{equation}\label{eq:singular-slow-differential}
 \mathcal{F} F_\alpha
 \leq
 \beta|\nabla v|^{p-2}
 \langle\nabla v,\nabla F_\alpha\rangle
 -c_n(y-z)^2
 -(p-1)(\alpha-1)z^2+c_\delta Ly.
\end{equation}

Choose $\varphi$ as in \eqref{eq:slow-auxiliary-function}, with the parameters
from Lemma \ref{lem:degenerate-slow-shift} and $K\Lambda_{\max}$ replaced by $L$.
If $L=0$, take $\varphi\equiv0$. Define
\begin{equation}\label{eq:singular-slow-shift}
 f(x,t)=F_\alpha(x,t)-\varphi(t).
\end{equation}
By \eqref{eq:slow-auxiliary-function}, we have
\begin{equation}\label{eq:singular-slow-phi-bound}
 0\leq\varphi(t)\leq
 \frac{n\alpha^2\delta^2}
 {(p-1)^2(\alpha-1)}L,
 \qquad t>0.
\end{equation}
As in \cite[proof of Lemma 2.2]{Surig2025}, we obtain, almost everywhere on $\{f>0\}$,
\begin{equation}\label{eq:singular-slow-shift-inequality}
 \mathcal{F} (f)
 \leq
 \beta|\nabla v|^{p-2}
 \langle\nabla v,\nabla f\rangle
 -c_1f^2-c_2yf.
\end{equation}

Let $\Omega\subset M$ be open and set $Q=\Omega\times[0,T]$.
For $\eta$ as in Lemma \ref{lem:degenerate-slow-caccioppoli}, we obtain from
\eqref{eq:singular-slow-shift-inequality}, for all sufficiently large
$\lambda>1$ depending only on $n,p,q,\alpha$,
\begin{equation}\label{eq:singular-slow-energy}
\begin{aligned}
 \left[\int_\Omega f_+^\lambda\eta^2\right]_0^T
 +\lambda c_1\int_Q f_+^{\lambda+1}\eta^2
 &\leq
 2\int_Q f_+^\lambda\eta\partial_t\eta+
 \frac{8\delta\lambda}{(p-1)^2(\lambda-1)}
 \int_Q\Lambda f_+^\lambda|\nabla\eta|^2.
\end{aligned}
\end{equation}
For $R>0$, set
\begin{equation}\label{eq:singular-slow-cylinders}
 Q_R=B_{x_0,R}\times[0,T],
 \qquad
 Q_{\frac{R}{2}}=B_{x_0,\frac{R}{2}}
 \times\left[\frac{T}{2},T\right].
\end{equation}
Choose the cutoff $\eta$ as in \eqref{eq:degenerate-combined-cutoff}.
The growth condition \eqref{eq:intro-growth} gives
\begin{equation}\label{eq:singular-local-coefficient-bound}
 \Lambda(v,\nabla v)
 \leq A\bigl(1+d_g(o,x_0)+R\bigr)^\gamma
 \qquad\text{on }Q_R.
\end{equation}
Applying \eqref{eq:singular-slow-energy} with $\Omega=M$ and this cutoff,
and using \eqref{eq:degenerate-cutoff-derivative-bounds},
\eqref{eq:singular-local-coefficient-bound} and H\"older's inequality, we obtain
\begin{equation}\label{eq:singular-slow-integral-bound}
\begin{aligned}
 \|f_+\|_{L^{\lambda+1}(Q_{\frac{R}{2}})}
 &\leq \frac{1}{c_1}
 \left(
 \frac{2(\lambda+1)}{\lambda T}
 +\frac{32\delta A(\lambda+1)^2
 \bigl(1+d_g(o,x_0)+R\bigr)^\gamma}
 {(p-1)^2(\lambda-1)R^2}
 \right)\\
 &\qquad\times
 \bigl(T\operatorname{vol}(B_{x_0,R})\bigr)^{\frac{1}{\lambda+1}}.
\end{aligned}
\end{equation}
Since ${\rm Ric}\geq-Kg$, Lemma \ref{lem:volume-growth} yields
\begin{equation}\label{eq:singular-slow-volume-factor}
 \bigl(T\operatorname{vol}(B_{x_0,R})\bigr)^{\frac{1}{\lambda+1}}
 \leq
 \exp\left(
 \frac{\log(\omega_n T)+n\log R
 +\sqrt{(n-1)K}\,R}{\lambda+1}
 \right).
\end{equation}
We first consider the case $2-p<\gamma<1$ and take
$\lambda=\lambda(R)=R^{\frac{3-\gamma}{2}}$.
Then, as $R\rightarrow\infty$,
\begin{equation}\label{eq:singular-slow-sublinear-limits}
 \frac{2(\lambda+1)}{\lambda T}\longrightarrow\frac{2}{T},
 \qquad
 \frac{32\delta A(\lambda+1)^2(1+d_g(o,x_0)+R)^\gamma}
 {(p-1)^2(\lambda-1)R^2}\longrightarrow0
 \quad\text{as }R\rightarrow\infty.
\end{equation}
Combining \eqref{eq:singular-slow-integral-bound}--\eqref{eq:singular-slow-sublinear-limits},
we obtain
\begin{equation}\label{eq:singular-slow-norm-limit}
 \limsup_{R\rightarrow\infty}
 \|f_+\|_{L^{\lambda(R)+1}(Q_{\frac{R}{2}})}
 \leq \frac{2}{c_1T}.
\end{equation}
Using the same pointwise comparison as in the proof of Theorem \ref{thm:intro-slow-pgt2},
with a fixed neighborhood $E_\xi=B(x_0,r_\xi)\times[T/2,T/2+\tau_\xi]$
where $0<\tau_\xi<T/2$, we obtain $f_+(x_0,\frac{T}{2})\leq\frac{2}{c_1T}$.
Taking $T=2t$ and using \eqref{eq:singular-slow-phi-bound}, we obtain
\begin{equation}\label{eq:singular-slow-pointwise-sublinear}
 F_\alpha(x_0,t)
 \leq f_+(x_0,t)+\varphi(t)
 \leq \frac{1}{c_1t}
 +\frac{n\alpha^2\delta^2}
 {(p-1)^2(\alpha-1)}L.
\end{equation}
We next consider the case $\gamma=1$.
Write $H_K=\sqrt{(n-1)K}$ and take $\lambda=\lambda(R)=cR$,
where $c>0$ is fixed. By \eqref{eq:singular-slow-volume-factor}, we have
\begin{equation}\label{eq:singular-slow-volume-linear-limit}
 \limsup_{R\rightarrow\infty}
 \bigl(T\operatorname{vol}(B_{x_0,R})\bigr)^{\frac{1}{\lambda(R)+1}}
 \leq e^{\frac{H_K}{c}}.
\end{equation}
Moreover, as $R\rightarrow\infty$,
\begin{equation}\label{eq:singular-slow-linear-limits}
 \frac{2(\lambda+1)}{\lambda T}
 \longrightarrow\frac{2}{T},
 \qquad
 \frac{32\delta A(\lambda+1)^2
 (1+d_g(o,x_0)+R)}
 {(p-1)^2(\lambda-1)R^2}
 \longrightarrow\frac{32\delta Ac}{(p-1)^2}.
\end{equation}
Combining \eqref{eq:singular-slow-integral-bound},
\eqref{eq:singular-slow-volume-linear-limit} and \eqref{eq:singular-slow-linear-limits},
and using the same pointwise comparison, we obtain
\begin{equation}\label{eq:singular-slow-midtime-linear}
 f_+\left(x_0,\frac{T}{2}\right)
 \leq
 \frac{e^{\frac{H_K}{c}}}{c_1}
 \left(
 \frac{2}{T}+\frac{32\delta Ac}{(p-1)^2}
 \right).
\end{equation}
Taking $T=2t$ and using \eqref{eq:singular-slow-phi-bound}, we obtain
\begin{equation}\label{eq:singular-slow-linear-estimate-c}
 F_\alpha(x_0,t)
 \leq
 \frac{e^{\frac{H_K}{c}}}{c_1}
 \left(
 \frac{1}{t}+\frac{32\delta Ac}{(p-1)^2}
 \right)
 +\frac{n\alpha^2\delta^2}
 {(p-1)^2(\alpha-1)}L.
\end{equation}
If $H_K>0$, choosing $c=H_K$ in \eqref{eq:singular-slow-linear-estimate-c} gives
\begin{equation}\label{eq:singular-slow-linear-estimate-proof}
 F_\alpha(x_0,t)
 \leq
 \frac{en\alpha^2\delta}
 {(p-1)(p+\alpha n\delta)}
 \left(
 \frac{1}{t}+
 \frac{32\delta A\sqrt{(n-1)K}}{(p-1)^2}
 \right)
 +\frac{n\alpha^2\delta^2}
 {(p-1)^2(\alpha-1)}L.
\end{equation}
If $H_K=0$, letting $c\rightarrow0^+$ in \eqref{eq:singular-slow-linear-estimate-c} gives
\begin{equation}\label{eq:singular-slow-final-zero-case}
 F_\alpha(x_0,t)
 \leq
 \frac{1}{c_1t}
 +\frac{n\alpha^2\delta^2}
 {(p-1)^2(\alpha-1)}L,
\end{equation}
Thus \eqref{eq:singular-slow-pointwise-sublinear} also holds when $H_K=0$.
For any original time $t_0>0$, take $t=t_0-\sigma$ with $0<\sigma<t_0$ and let $\sigma\rightarrow0^+$.
Taking the supremum over $x_0\in M$ completes the proof.
\end{proof}

\subsection{Fast diffusion}
\label{subsec:singular-fast}

As before, we assume that $D=1-q(p-1)>0$ and $p-nD>0$
and use the pressure variable \eqref{eq:intro-fast-pressure}.
We use the manifold assumptions of Subsection \ref{subsec:singular-slow},
conditions \eqref{eq:intro-growth}--\eqref{eq:intro-variable-curvature},
and the notation of Subsection \ref{subsec:degenerate-fast}. In particular,
\begin{equation}\label{eq:singular-fast-operators}
 \mathcal{F}=\partial_t-\frac{D}{p-1}v\mathcal{L},
 \qquad
 F_\alpha=y+\alpha z,\qquad 0<\alpha<1.
\end{equation}
\begin{proof}[\textbf{Proof of Theorem \ref{thm:intro-fast-plt2}}]
Fix $0<\alpha<1$, $x_0\in M$, and $T>0$.
Since $k(x)\Lambda\leq L$, the curvature term satisfies
\begin{equation}\label{eq:singular-fast-curvature}
 c_Dk(x)|\nabla v|^{2(p-1)}
 =c_Dk(x)\Lambda y
 \leq c_DLy.
\end{equation}
Using this bound in the pointwise calculation in \cite{WC2014}
(see also \cite[Lemma 3.1]{Surig2025}), we obtain
\begin{equation}\label{eq:singular-fast-differential}
\begin{aligned}
 \mathcal{F} F_\alpha
 &\leq
 -\beta|\nabla v|^{p-2}
 \langle\nabla v,\nabla F_\alpha\rangle
 -c_n(y+z)^2
 -(p-1)(1-\alpha)z^2+c_DLy.
\end{aligned}
\end{equation}

Let $c_0,c_1,c_2$ be as in Lemma \ref{lem:degenerate-fast-shift}.
Since $4c_0c_1-c_2^2=4(p-1)^2(1-\alpha)(p-nD)/(nD\alpha^2)>0$, we may set
\begin{equation}\label{eq:singular-fast-phi-bound}
 \varphi(t)\equiv CL,\qquad
 C=\frac{c_D}{2\sqrt{c_0c_1}-c_2}>0.
\end{equation}
Here $C$ depends only on $n,p,q,\alpha$. Define
\begin{equation}\label{eq:singular-fast-shift}
 f(x,t)=F_\alpha(x,t)-\varphi(t).
\end{equation}
Choose
\begin{equation}\label{eq:singular-fast-epsilon-range}
 0<\varepsilon_3<c_1-\frac{c_2^2}{4c_0}
 =\frac{(p-1)(p-nD)}{p(1-\alpha)+\alpha nD}.
\end{equation}
For each fixed $\varepsilon_3$, choose $\theta>0$ such that
$c_2+\theta<2\sqrt{c_0(c_1-\varepsilon_3)}$.
Using the expansion in \cite[proof of Lemma 3.2]{Surig2025} and
$c_2\varphi+c_DL=2\sqrt{c_0c_1}\,\varphi$, and completing the square,
we obtain, on $\{f>0\}$,
\begin{equation}\label{eq:singular-fast-shift-inequality}
 \mathcal{F} f
 \leq-\beta|\nabla v|^{p-2}\langle\nabla v,\nabla f\rangle
 -\varepsilon_3f^2-\theta yf.
\end{equation}
Let $\Omega\subset M$ be open and set $Q=\Omega\times[0,T]$.
For $\eta$ as in Lemma \ref{lem:degenerate-fast-caccioppoli}, the same integral
argument as for \eqref{eq:singular-slow-energy}, with $D$ in place of $\delta$,
gives, for all sufficiently large $\lambda>1$ depending only on $n,p,q,\alpha,\varepsilon_3$,
\begin{equation}\label{eq:singular-fast-energy}
\begin{aligned}
 \left[
 \int_\Omega f_+^\lambda\eta^2
 \right]_0^T
 +\lambda\varepsilon_3
 \int_Q f_+^{\lambda+1}\eta^2
 &\leq
 2\int_Q f_+^\lambda\eta\partial_t\eta+
 \frac{8D\lambda}{(p-1)^2(\lambda-1)}
 \int_Q\Lambda f_+^\lambda|\nabla\eta|^2.
\end{aligned}
\end{equation}

For $R>0$, set
\begin{equation}\label{eq:singular-fast-cylinders}
 Q_R=B_{x_0,R}\times[0,T],
 \qquad
 Q_{\frac{R}{2}}=B_{x_0,\frac{R}{2}}\times\left[\frac{T}{2},T\right].
\end{equation}
Choose the cutoff $\eta$ as in \eqref{eq:degenerate-combined-cutoff}.
Applying \eqref{eq:singular-fast-energy} with $\Omega=M$ and this cutoff,
and using \eqref{eq:degenerate-cutoff-derivative-bounds},
\eqref{eq:singular-local-coefficient-bound} and H\"older's inequality, we obtain
\begin{equation}\label{eq:singular-fast-integral-bound}
\begin{aligned}
 \|f_+\|_{L^{\lambda+1}(Q_{\frac{R}{2}})}
 &\leq \frac{1}{\varepsilon_3}
 \left(
 \frac{2(\lambda+1)}{\lambda T}
 +\frac{32DA(\lambda+1)^2
 \bigl(1+d_g(o,x_0)+R\bigr)^\gamma}
 {(p-1)^2(\lambda-1)R^2}
 \right)\\
 &\qquad\times
 \bigl(T\operatorname{vol}(B_{x_0,R})\bigr)^{\frac{1}{\lambda+1}}.
\end{aligned}
\end{equation}
For $2-p<\gamma<1$, take $\lambda=\lambda(R)=R^{\frac{3-\gamma}{2}}$.
Letting $R\rightarrow\infty$ in \eqref{eq:singular-fast-integral-bound},
and using \eqref{eq:singular-slow-volume-factor} together with the same pointwise
comparison as in the proof of Theorem \ref{thm:intro-slow-plt2}, we obtain
\begin{equation}\label{eq:singular-fast-midtime-sublinear}
 f_+\left(x_0,\frac{T}{2}\right)\leq\frac{2}{\varepsilon_3T}.
\end{equation}
For any original time $t>0$, take $T=2(t-\sigma)$ with $0<\sigma<t$ and let $\sigma\rightarrow0^+$.
Since $\varphi$ is independent of $\varepsilon_3$, we may then let
$\varepsilon_3\rightarrow c_1-\frac{c_2^2}{4c_0}$ from below. Using $F_\alpha=f+\varphi$, we obtain
\begin{equation}\label{eq:singular-fast-pointwise-sublinear}
 F_\alpha(x_0,t)
 \leq f_+(x_0,t)+\varphi(t)
 \leq\frac{p(1-\alpha)+\alpha nD}
 {(p-1)(p-nD)t}+CL.
\end{equation}

We next consider the case $\gamma=1$.
Write $H_K=\sqrt{(n-1)K}$ and take $\lambda=\lambda(R)=cR$,
where $c>0$ is fixed.
The limits \eqref{eq:singular-slow-volume-linear-limit} and
\eqref{eq:singular-slow-linear-limits} hold with $\delta$ replaced by $D$.
Combining them with \eqref{eq:singular-fast-integral-bound}
and using the same pointwise comparison, we obtain
\begin{equation}\label{eq:singular-fast-midtime-linear}
 f_+\left(x_0,\frac{T}{2}\right)
 \leq\frac{e^{\frac{H_K}{c}}}{\varepsilon_3}
 \left(\frac{2}{T}+\frac{32DAc}{(p-1)^2}\right).
\end{equation}
Again, taking $T=2(t-\sigma)$ and letting $\sigma\rightarrow0^+$ and then
$\varepsilon_3\rightarrow c_1-\frac{c_2^2}{4c_0}$ from below, we obtain
\begin{equation}\label{eq:singular-fast-linear-estimate-c}
 F_\alpha(x_0,t)
 \leq
 \frac{e^{\frac{H_K}{c}}[p(1-\alpha)+\alpha nD]}
 {(p-1)(p-nD)}
 \left(\frac{1}{t}+\frac{32DAc}{(p-1)^2}\right)+CL.
\end{equation}
If $H_K>0$, choosing $c=H_K$ gives
\begin{equation}\label{eq:singular-fast-pointwise-linear}
 F_\alpha(x_0,t)
 \leq
 \frac{e[p(1-\alpha)+\alpha nD]}
 {(p-1)(p-nD)}
 \left(
 \frac{1}{t}+\frac{32DA\sqrt{(n-1)K}}{(p-1)^2}
 \right)+CL.
\end{equation}
If $H_K=0$, letting $c\rightarrow0^+$ in \eqref{eq:singular-fast-linear-estimate-c} gives
\begin{equation}\label{eq:singular-fast-final-zero-case}
 F_\alpha(x_0,t)
 \leq\frac{p(1-\alpha)+\alpha nD}
 {(p-1)(p-nD)t}+CL,
\end{equation}
Since $x_0\in M$ and $t>0$ are arbitrary, taking the supremum over $x_0\in M$
completes the proof.
\end{proof}

\bibliographystyle{Plain}

\end{document}